\pdfoutput=1
\documentclass[reqno]{amsart}

\usepackage{enumerate}
\usepackage{centernot}
\usepackage{mathtools}
\usepackage{stmaryrd}
\usepackage{float}
\usepackage{amssymb}
\usepackage{graphicx}
 \usepackage{amsfonts}
\usepackage{microtype} 
\usepackage{tikz-cd}
\usepackage[symbol]{footmisc}
\usepackage[english]{babel}
\usepackage[pagewise]{lineno}
\usepackage{blindtext}
\usepackage{kantlipsum}
\usepackage{array}
\usepackage{mathrsfs}

    \newtheorem{innercustomcon}{Conjecture}
\newenvironment{customcon}[1]
{\renewcommand\theinnercustomcon{#1}\innercustomcon}
  {\endinnercustomcon}

\newtheorem{theorem}{Theorem}

\newtheorem{proposition}[theorem]{Proposition}
\newtheorem{lemma}[theorem]{Lemma}

\theoremstyle{definition}
\newtheorem{definition}[theorem]{Definition}
\newtheorem{remark}[theorem]{Remark}

\newtheorem{example}[theorem]{Example}

\usepackage{hyperref}
\hypersetup{
colorlinks   = true, 
urlcolor     = oxfordblue, 
linkcolor    = oxfordblue, 
citecolor   = phthalogreen 
}

\usepackage[style=alphabetic, url = false, eprint=false, maxnames=10]{biblatex}
\numberwithin{equation}{section}
\definecolor{oxfordblue}{rgb}{0.0, 0.13, 0.28}
\definecolor{phthalogreen}{rgb}{0.07, 0.21, 0.14}

\newcommand\numberthis{\addtocounter{equation}{1}\tag{\theequation}}

\makeatletter
\newsavebox\myboxA
\newsavebox\myboxB
\newlength\mylenA
\newcommand*\xoverline[2][0.70]{%
	\sbox{\myboxA}{$\m@th#2$}%
	\setbox\myboxB\null
	\ht\myboxB=\ht\myboxA%
	\dp\myboxB=\dp\myboxA%
	\wd\myboxB=#1\wd\myboxA
	\sbox\myboxB{$\m@th\overline{\copy\myboxB}$}
	\setlength\mylenA{\the\wd\myboxA}
	\addtolength\mylenA{-\the\wd\myboxB}%
	\ifdim\wd\myboxB<\wd\myboxA%
	\rlap{\hskip 0.8\mylenA\usebox\myboxB}{\usebox\myboxA}%
	\else
	\hskip -0.5\mylenA\rlap{\usebox\myboxA}{\hskip 0.5\mylenA\usebox\myboxB}%
	\fi}
\makeatother

\usepackage{hyperref}
\usepackage{cleveref}
\usepackage{theoremref}
\usepackage{lmodern}

\let\geq\geqslant
\let\leq\leqslant

\DeclareMathOperator*{\id}{Id}

\newcommand\interint[2]{\left\llbracket 1, 5\right\rrbracket}

{\end{tcolorbox}}

\newcommand{\mU}{\ensuremath{\mathcal{U}}}

\newcommand{\mT}{\ensuremath{\mathcal{T}}}

\newcommand{\mF}{\ensuremath{\mathcal{F}}}

\newcommand{\mY}{\ensuremath{\mathcal{Y}}}
\newcommand{\mN}{\ensuremath{\mathcal{N}}}

\newcommand{\mZ}{\ensuremath{\mathcal{Z}}}

\newcommand{\mB}{\ensuremath{\mathcal{B}}}

\newcommand{\mane}{Ma\~n\'e\ }

\usepackage{boondox-calo}

\title{Eliminating reversible orbits}
\author{Shahriar Aslani, Abdol-Reza Mansouri, Daniel Offin} 

\address{48 University Ave.
Jeffery Hall
Kingston, ON K7L 3N6
Canada} 
\email{s.aslani@pm.me, mansouri@queensu.ca, offind@queensu.ca}

\begin{document}
\maketitle
    \begin{abstract}
        We revisit and refine the concept of reversible Hamiltonians and reversible orbits, inspired by Bernard \cite{Ber24}. Furthermore, we show that by adding a generic magnetic Hamiltonian to a classical Hamiltonian, the resulting perturbed Hamiltonian admits no reversible orbits. 
    \end{abstract}
\section{Introduction}
 
 Consider $M$ as a smooth Riemannian manifold with dimension greater than or equal to two. Throughout the literature, a Hamiltonian $H:T^*M \to \mathbb{R}$ is called \textit{reversible} if $H=H \circ \mathfrak{R}$, where $\mathfrak{R}:T^*_qM \to T^*_qM$ is defined as $(q,p) \mapsto (q,-p)$. 
    We refer to the mapping $\mathfrak{R}$ as the \textit{natural reversing involution}. \\ 
The study of reversible Hamiltonian systems is central to several areas of dynamical systems and celestial mechanics. For a such a Hamiltonian $H$, $\big(Q(t),P(t)\big)$ is an orbit of the Hamiltonian vector field of $H$ if and only if $\big(Q(-t),-P(-t)\big)$ is an orbit. \\
 A Hamiltonian orbit $\theta(t)$ of $H$ is called \textit{reversible} whenever $\theta$ is non-stationary periodic and $\big(Q(t),P(t)\big)$ and $\big(Q(-t),-P(-t)\big)$ are different parameterizations of the same orbit. \\  
    Varying terminology, such as \textit{libration} and \textit{symmetric orbit}, is used to name such orbits. See \cite{Bolotin1978LibrationIS, Devaney} for example. 

    Our main goal in this paper is to show that a perturbed classical Hamiltonian by a generic magnetic term has no reversible orbit; see Theorem \ref{mainthm}. To do so, we need to provide a coordinate independent definition of a reversible Hamiltonian and a reversible orbit. In Example \ref{example}, we explain why this is a necessary preliminary step before studying how reversible orbits can be eliminated by a magnetic perturbation. 

    In all that follows, the use of local coordinates $x=(q,p)$ on $T^*M$ will assume given local Darboux coordinates, and bases for the fibers of $TM$ and $T^*M$ will be defined accordingly. In addition, the underlying Riemannian metric on $M$ will be such that these bases will be orthonormal. 
    
        \begin{definition}
            We say $t_0$ is a \textit{neat time} of a Hamiltonian orbit $\big( Q(t),P(t)\big)$ if 
                \begin{itemize}
                    \item $Q(t_0)$ is not a self-intersection point of $Q(t)$
                    \item $\dot{Q}(t_0) \ne 0$.
                \end{itemize}
              An orbit is called \textit{neat} if it admits a neat time.
        \end{definition}

         For an orbit $\theta(t)=\big(Q(t),P(t)\big)$, we say $t_0$ is a \textit{brake time} if $\theta(t_0)$ is not a stationary point and $\dot{Q}(t_0)=0$; also, $Q(t_0)$ is called a \textit{brake point}.

        If $\theta=\big(Q,P\big)$ is a reversible orbit, then $\theta$ is not neat: the canonical projection $Q$ of the orbit $\theta$ oscillates between two brake points, and all non-brake points of $Q$ are self-intersections points.

             A \textit{brake orbit} is an orbit that admits a brake point. In celestial mechanics, a brake time corresponds to a configuration in which all the masses instantaneously come to rest. Due to time-reversal symmetry, a periodic brake orbit of a reversible Hamiltonian must be a reversible orbit.

            Recall that a Hamiltonian is convex in the fiber direction (\textit{convex} for short) if $\partial^2_{pp}H(q,p)$ is positive-definite for all $(q,p) \in T^*M$. Note that positive-definiteness of $\partial_{pp}^2H(q,p)$ is independent of the choice of basis on $T^*_qM$, and is
            hence well-defined.
            
            By \cite{Ber24}, Proposition 1, a non-neat orbit of a convex Hamiltonian is a \textit{round-trip orbit}:
    
         \begin{definition}[round-trip orbit]\label{Def.RTO}
            A $\mT$-periodic orbit $\theta(t)=\big(Q(t),P(t)\big)$ is called round-trip if it admits two brake times in $[0, \mT)$, and if there exists an orientation-reversing diffeomorphism $\sigma:\mathbb{R}/\mT \mathbb{Z} \to \mathbb{R}/\mT \mathbb{Z}$ such that $$(Q\circ \sigma)(t)=Q(t).$$ 
         \end{definition}
    
            \begin{remark}
                 Every orientation-reversing diffeomorphism on $S^1$ admits exactly two fixed points. For $\sigma$ introduced in the above definition, the fixed points of $\sigma(t)$ are the brake points of $\theta(t)$. 
            \end{remark}
            Let $H:T^*M \to \mathbb{R}$ be a convex Hamiltonian. Given $(q,p) \in T^*M$ such that $\partial_pH(q,p) \ne 0$, because of convexity of $H$, there exists a unique $\tilde{p}(q,p)\in T_q^*M$ such that 
                \begin{itemize}
                    \item $\partial_pH(q,p)$ and $\partial_p(q,\tilde{p})$ are linearly dependent 
                    \item $H(q,p)=H(q,\tilde{p})$. 
                \end{itemize}
            Consider the mapping $R:T^*M \to T^*M$ defined as $(q,p) \mapsto \big(q,\tilde{p}(q,p)\big)$. We call $R$ the \textit{reversing involution subjected to $H$}. This mapping is studied in Section 2 of this paper.   
        \begin{definition}[reversible orbit]\label{rev.orbit}
            Let $H$ be a convex Hamiltonian. We say $\theta$ is a reversible orbit of $H$ if $\theta$ is round-trip, and $dR_{\theta(t)}$ is anti-symplectic for all non-brake times $t$, 
            where $R$ is the reversing involution subjected to $H$. 
        \end{definition}
    The concept of an anti-symplectic map is reviewed in Section 2. 
            \begin{definition}
                A Hamiltonian $H:T^*M \to \mathbb{R}$ is called classical if 
                $$
                    H(q,p)=\mB_q(p,p)+u(q), 
                $$
                where $\mB_q$ is a positive-definite symmetric bilinear form on $T^*_qM$, and $u \in C^2(M)$. 

                Since $M$ is assumed Riemannian, for a classical Hamiltonian $H$ there exists a positive-definite symmetric matrix $A(q)$, such that for all $(q,p) \in T^*M$                 
                $$
                    H(q,p)=\langle A(q)p,p\rangle+u(q),
                $$ 
                where $\langle .,.\rangle$ denotes the inner product on the fiber $T^*_qM$, induced by the
                Riemannian structure on $M$.   
            \end{definition}
        In this paper, we denote the set of $C^2$ vector fields on $M$ by $\frak{X}(M)$. And, we equip $\mathcal{X}(M)$ with the $C^2$ Whitney topology. 
\begin{theorem}[main theorem]\label{mainthm}
                Let $M$ be a smooth compact Riemannian manifold of dimension $\dim(M) \geq 2$. Assume that $H:T^*M \to \mathbb{R}$ is a $C^2$ convex classical Hamiltonian. 
                Let $\mN_H \subset \mathcal{X}(M)$ be the set of all $C^2$ vector fields $F \in \mathcal{X}(M)$ such that $(q,p)\mapsto K(q,p)=H(q,p)+\langle F(q),p\rangle$ admits a reversible orbit (reversible as it is defined in Definition \ref{rev.orbit}). Then, $\mN_H$ is a closed nowhere dense subset of $\mathcal{X}(M)$.
            \end{theorem}

        Consider the \mane critical value
            $$ 
                e(H):= \inf_{f \in C^2(M)} \sup_{q \in M} H\big(q,df(q)\big)
            $$
        associated with a convex Hamiltonian $H$. \\ 
        For each \textit{subcritical energy level} $k < e(H)$, the set $\pi\big(H^{-1}(k)\big)$ is called the \textit{Hill region} subjected to the $k$-energy level, where $\pi:T^*M \to M$ denotes the canonical projection. For a \textit{supercritical energy level} $k> e(H)$, the canonical projection of the energy level $\pi\big(H^{-1}(k)\big)$ is the entire configuration space $M$.   

            Given $q \in M$, denote by $\big(q,p_{\min}(q)\big)$ the minimum of $H|_{T_q^*M}$. Since $H$ is convex, for each $q\in M$, $p_{\min}(q)$ is determined uniquely. \\ 
             If $(q,p)$ belongs to a supercritical energy level of a convex Hamiltonian $H$, then $\partial_pH(q,p)$ does not vanish: note that $\partial_pH(q,p)=0$ if and only if $p=p_{\min} (q)$, and for each $f \in C^2(M)$, we have $\sup_{q \in M} H(q,df(q)) \geq H\big(q,p_{\min}(q)\big)$; therefore, $e(H) \geq H\big(q, p_{min}(q)\big)$. \\
             Hence, there are no brake orbits in a supercritical energy level of a convex Hamiltonian. 

          Seifert \cite{Seifert} proved the existence of a reversible orbit in a sub-critical energy level of a classical Hamiltonian, provided by the Hill region subjected to that energy level is diffeomorphic to a disk.  

    In the case where $M$ is diffeomorphic to the product of a smooth manifold and $[0,1]$, Kozlov \cite{kolozov} demonstrated that there exists a reversible orbit in a given sub-critical energy level of a classical Hamiltonian.

        For a reversible convex Hamiltonian $H:T^*M \to \mathbb{R}$, Weinstein \cite{Weinstein78} shows the existence of a reversible orbit in energy levels for which the Hill region is diffeomorphic to a disk. 

    The mentioned results suggest that reversible orbits cannot be eliminated by adding a potential to the Hamiltonian, where by a \textit{potential} we mean a Hamiltonian that is constant along the fibers. \\ 
    Suppose $H$ is a classical Hamiltonian and $\theta$ is a reversible orbit of $H$. For a small enough $C^2$ potential $u$, the perturbed flow remains transverse to $\{p=0\}$ near the brake points of $\theta$. A periodic brake orbit that meets $\{p=0\}$ twice is expected for the perturbed flow; and, since $H+u$ remains reversible, this periodic orbit must be reversible. 

         Consider a Hamiltonian $\langle F(q),p \rangle$ defined on $T^*M$, where $F \in \frak{X}(M)$, and $\langle .,.\rangle$ is the natural pairing. We refer to such Hamiltonians as \textit{magnetic}. 

    The fiberwise Hessian of a given Hamiltonian $\underline{H}$ would be invariant under perturbation via adding a magnetic Hamiltonian. That is to say, $\partial^2_{pp}\underline{H}=\partial^2_{pp}H$, where $H=\underline{H}+\langle F(q),p\rangle$. So, a \textit{magnetic perturbation} of a convex Hamiltonian remains convex.           

         It has long been speculated that non-neat orbits would disappear in the presence of a magnetic term. See Section 7 of \cite{GluckZiller+1984+65+98} for instance, where Hamiltonians like
        \begin{equation}\label{GZ_Ham}
            H(q,p)=\alpha(p_1^2+p_2^2)+\beta(q_1^2+q_2^2)+q_1p_2-q_2p_1, \quad \alpha,\beta \in \mathbb{R},
        \end{equation}
        are studied on $S^2$. Note that $q_1p_2-q_2p_1$ in (\ref{GZ_Ham}) is a magnetic Hamiltonian on $S^2$.\\ 
        Similar effort has been made in \cite{DEALMEIDA1990391}. \\ These studies are restricted to Hamiltonians that admit only two periodic orbits, see \cite{Hofer}. 

        One cannot immediately rule out the existence of reversible orbits for a magnetic perturbation of a convex Hamiltonian: 
        
\begin{example}\label{example}
    Let $H:T^* M\to \mathbb{R}$ be given as 
        \begin{equation}
            H(q,p)=\lVert p- \mathbf{v}^\flat(q)\rVert^2_q +u(q),
        \end{equation}
    where $\mathbf{v}$ is a locally curl-free vector field on $M$, $^\flat$ is the musical isomorphism from $T_qM$ to $T^*M$ induced by the Riemannian metric on $M$, and $\lVert . \rVert$ the fiber metric on $T^*_qM$. 

        The Hamiltonian flow of $H$ admits a different time-reversal symmetry than the natural one. The mapping $R$ defined as $(q,p) \mapsto \big(q,-p+2\mathbf{v}^{\flat}(q)\big)$ is an involution, and $H$ satisfies $H\circ R=H$. 
        
    Also, $H$ can be written as a classical Hamiltonian plus a magnetic term 
        \begin{equation}\label{ABham2}
            H(q,p)=\lVert p\rVert_q^2+\tilde{u}(q)-2\langle \mathbf{v}(q),p\rangle.
        \end{equation}    
        
        The Hamiltonian $H$ is similar to the Aharanov-Bohm Hamiltonian which is broadly studied in mathematical physics; see \cite{ABhamiltonian1959,Berry1986QuantumSW} among many other works. 

    Via the \textit{vertical symplectic change of coordinates} $\varphi:T^*M \to T^*M$ defined as $(q,p) \mapsto \big(q,p-\mathbf{v}^\flat(q)\big)=:(q,\bar{p})$, we may transform $H$ to a reversible Hamiltonian. This is only possible when $\mathbf{v}$ is a locally exact vector field; otherwise, $\varphi$ would not be a symplectomorphism. 

        In the new coordinates, we have $H\circ\varphi=\lVert \bar{p}\rVert^2_q+u(q)$, and $R\circ \varphi$ would be nothing but the natural reversing involution $(q,\bar{p}) \mapsto (q,-\bar{p})$.    
\end{example}
    As $H$ in the above example is conjugated to a classical reversible Hamiltonian, by imposing further conditions on $M$ (so that $M$ meets the assumptions of Kozlov's result \cite{kolozov} mentioned above) we can assure the existence of a reversible orbit in each sub-critical energy level. 
    
        Note that the Hamiltonian introduced in the above example is a very specific case of a magnetic perturbation. That is because, the set of exact $C^2$ vector fields is a meager subset of $\frak{X}(M)$. 

    Motivated by Example \ref{example}, we provide a coordinate-independent definition of a reversible Hamiltonian: 
        \begin{definition}[Reversible Hamiltonian]\label{rev.Ham}
            A convex Hamiltonian $H:T^*M \to \mathbb{R}$ is reversible if its associated reversing involution is antisymplectic.  
        \end{definition}            
    
  Here, we briefly justify the significance of the above definition.\\ 
    Note that the natural reversing involution is antisymplectic. \\
    Now, suppose that the reversing involution $R$ subjected to a Hamiltonian \\ $H:T^*M \to \mathbb{R}$ is antisymplectic. Then, locally, $R$ coincides with a mapping $(q,p) \mapsto \big(q,-p+df(q)\big)$, where $f:M \to \mathbb{R}$ is locally smooth. \\ 
        If $\varphi:T^*M \to T^*M$ is the vertical symplectomorphism $(q,p) \mapsto \big(q,p-df(q)\big)$, then $R \circ \varphi$ is the natural reversing involution.


    The so-called \textit{magnetic flow} can be viewed as the dynamics subjected to a Hamiltonian $H(q,p)=\lVert p\rVert_q^2+\langle F(q),p \rangle$. Generic properties of magnetic flows is studied in \cite{Miranda_2006,Miranda_2007,arbieto2016genericpropertiesmagneticflows,Rocha21}. \\ 
    The setting in which our main theorem is formulated is more general and contains the case of magnetic flows if $u \equiv 0$. 
    \subsection{Further questions} Regarding Theorem \ref{mainthm} stated above, we formulate the following two conjectures. \\ 
    The first, only weakens the assumptions on $H$. While the second, further strengthens the conclusion by asserting that all round-trip orbits can be eliminated by a generic magnetic perturbation. 

    \begin{customcon}{A}
        Theorem \ref{mainthm} stated above holds if $H:T^*M \to \mathbb{R}$ is a given reversible Hamiltonian (reversible as it is defined in Definition \ref{rev.Ham}).
    \end{customcon}

    \begin{customcon}{B}
           Assume that $H:T^*M \to \mathbb{R}$ is a given $C^2$ Hamiltonian. The following subset is nowhere dense and closed in $\mathcal{X}(M)$, 
            $$
                \mathcal{N}_H:=\{F \in \mathcal{X}(M) \mid (q,p) \mapsto H(q,p)+\langle F(q),p \rangle \quad \text{admits a round-trip orbit}\}.
            $$
    \end{customcon}

\section{The reversing involution subjected to a convex Hamiltonian}

Our discussion in this section applies to a convex $C^2$ Hamiltonian $H:T^*M \to \mathbb{R}$, which is not necessarily a classical Hamiltonian.

    Define 
    $$\tilde{M}_H:=\big\{q \in M \mid H|_{T^*_qM} \quad \text{admits a minimum}\big\}.$$ 

As $H$ is fiberwise convex, given $q \in \tilde{M}_H$, the mapping $p\mapsto H(q,p)$ admits a unique minimum. Denote by $\big(q,p_{\min}(q)\big)$ the minimum of $H|_{T_q^*M}$. 

    Moreover, define 
    \begin{equation}\label{Gamma}
        \Gamma_H:=\big\{\big(q,p_{\min}(q)\big) \mid q \in \tilde{M}_H\big\}.
    \end{equation}    
    Note that $\Gamma_H$ is a $C^1$ graph in $T^*\tilde{M}$, and it coincides with 
        $$\Gamma_H=\big\{(q,p) \in T^*M \mid \partial_pH(q,p)=0\big\}.$$ 

Because $H$ is fiberwise convex, given $(q,p) \in T^*M \setminus \Gamma_H$, there exists a unique $(q,\tilde{p})\in T^*M \setminus \Gamma_H$ such that the following holds 
\begin{itemize}
    \item $p \ne \tilde{p}$ 
    \item $\partial_pH(q,p)$ and $\partial_pH(q,\tilde{p})$ are linearly dependent 
    \item The points $(q,p)$ and $(q,\tilde{p})$ are in the same energy level. 
\end{itemize}

    In other words, if $(q,p) \in T^*M \setminus \Gamma_H$ is given, then $\tilde{p}(q,p):T_q^*M \to T^*_qM$ and $a:T^*M \setminus \Gamma_H \to \mathbb{R}^+$ are uniquely determined such that the following holds
        \begin{equation}\label{lin.dep.same-energy}
                \begin{cases}
                     \partial_pH(q,p)&=-a(q,p)\partial_pH(q,\tilde{p})  \\ 
                        H(q,p)&=H(q,\tilde{p})               
                \end{cases}.
    \end{equation}
    
Define $R_H:T^*M \setminus \Gamma_H \to T^*M \setminus \Gamma_H$ as 
        $$
            (q,p) \mapsto (q,\tilde{p}).
        $$
We refer to $R_H$ as the \textit{reversing involution subjected to $H$}. We omit the index $H$ and simply write $R$ whenever this does not lead to any ambiguity.
    
   Note that $(R \circ R)(x)=x$ holds i.e. $R$ is an involution. Recall the notation $x=(q,p) \in T^*M$. 

    The following proposition was previously established in \cite{Ber24}. We included a review here for completeness.
  \begin{proposition}
      The mapping $R$ defined above is differentiable at all points $x \notin \Gamma_H$.
  \end{proposition}
  \begin{proof}
Take the local (Darboux) coordinates $x=(q,p)$ on $T^*M$. To show that $R$ is differentiable at all points $x \in T^*M \setminus \Gamma$, it suffices to verify the criteria of the implicit function theorem for the following equation
            \begin{equation}\label{implicit}
                 \mF(q,p,\tilde{p},a):= \begin{bmatrix}
                        \big(\partial_pH(q,\tilde{p})\big)^T+a\big(\partial_pH(q,p)\big)^T \\
                        H(q,\tilde{p})-H(q,p)
                    \end{bmatrix}=0.
            \end{equation}
     
    That is the matter of checking whether $D_{(\tilde{p},a)}\mF$ is invertible. We have 
                \begin{equation}\label{determ.}
                       D_{(\tilde{p},a)}\mF_{(q,p,\tilde{p},a)}=
                            \begin{bmatrix}
                                    \partial^2_{pp}H(q,\tilde{p}) & \big(\partial_pH(q,p)\big)^T \\ 
                                    \partial_pH(q,\tilde{p}) & 0
                            \end{bmatrix}.
                \end{equation}
Notice that we consider $\partial_pH$ as a row vector.   

Suppose that $\begin{bmatrix}
    \mathbf{b} \\ c
\end{bmatrix}$ belongs to the kernel of $D_{(\tilde{p},a)}\mF_{(q,p,\tilde{p},a)}$, then 
    \begin{align*}
        &\partial^2_{pp}H(q,\tilde{p})\mathbf{b}+ c\partial_pH(q,p)^T=0 \quad \Rightarrow \quad \mathbf{b}=-c(\partial^2_{pp}H(q,\tilde{p}))^{-1}\partial_pH(q,p)^T, \numberthis \label{u=0}\\ 
        &\partial_pH(q,\tilde{p})\mathbf{b}=0.
    \end{align*}
            
            It follows from the above equations,
                \begin{equation}\label{3.1}
                    c \partial_pH(q,\tilde{p})\big(\partial^2_{pp}H(q,\tilde{p})\big)^{-1}\big(\partial_pH(q,p)\big)^T=0.
                \end{equation}
            As $(q,p) \notin \Gamma_H$, then $(q,\tilde{p}) \notin \Gamma_H$. Therefore, both $\partial_pH(q,p)$ and $\partial_pH(q,\tilde{p})$ are non-zero. Furthermore, since $\partial_pH(q,p)=a\partial_pH(q,\tilde{p})$, we may convert (\ref{3.1}) to 
                \begin{equation}\label{3.2}
                    ac \partial_pH(q,\tilde{p})\big(\partial^2_{pp}H(q,\tilde{p})\big)^{-1}\big(\partial_pH(q,\tilde{p})\big)^T=0.
                \end{equation}
            Because $(\partial^2_{pp}H(q,\tilde{p}))^{-1}$ is positive definite, (\ref{3.2}) implies that $c=0$, and from (\ref{u=0}) we conclude $\mathbf{b}=0$. 
    \end{proof}

Because $R$ is an involution, we have 
    \begin{equation}\label{R-lin.}
         dR_{R(x)} \circ dR_x=\id. 
    \end{equation}
Hence, $R:T^*M \setminus \Gamma_H$ is a diffeomorphism.  

           As $R$ is fiber-preserving, $dR$ has the following block form 
        \begin{equation} \label{dR}
            dR_x=
                \begin{bmatrix}
                    I & 0 \\ 
                    \partial_q\tilde{p}(x) & \partial_p\tilde{p}(x)
                \end{bmatrix}. 
        \end{equation}

         Let $\theta(t)=\big(Q(t),P(t)\big)$ be a $\mT$-periodic round-trip orbit of $H$, and assume that $t_0$ is a non-brake time of $\theta(t)$. 

         Brake points are isolated along a brake orbit: if $\dot{Q}(t_b)=0$, then \\$\ddot{Q}(t_b)=\partial^2_{pp}H\big(Q(t_b),P(t_b)\big)\dot{P}(t_b) \ne 0$; that is because, $\partial^2_{pp}H\big(Q(t_b),P(t_b)\big)$ is invertible (as $H$ is convex), and $\dot{P}(t_b) \ne 0$ since $\theta$ is non-stationary.
         
         So, if $t_0$ is a non-brake point, there exists an open neighbourhood $I \subset [0,\mT)$ of $t_0$ such that $I$ does not contain a brake time. For $t \in I$, we have 
                \begin{equation}\label{rever.relation}
            R\big(\theta(t)\big)=\theta\big(\sigma(t)\big),
                \end{equation}
         where $\sigma$ is introduced in Definition \ref{Def.RTO}.

     Let $\theta(t_0)=x_0$. By differentiating (\ref{rever.relation}) with respect to $t$, at $t=t_0$, 
        \begin{equation}\label{Ham.vec.feild}
            dR_{x_0}V_H(x_0)=\dot{\sigma}(t_0)V_H\big(R(x_0)\big),
        \end{equation}
     where $V_H$ denotes the Hamiltonian vector field of $H$.  
     
     Since $Q(t)=Q\big(\sigma(t)\big)$,
        \begin{equation}\label{sigma-prime}
            \dot{Q}(t_0)=\dot{\sigma}(t_0)\dot{Q}\big(\sigma(t_0)\big)
        \end{equation}
    By (\ref{lin.dep.same-energy}, \ref{dR}, \ref{Ham.vec.feild}, \ref{sigma-prime}), we have 
         \begin{equation}\label{a.sigma.rel.}
             \dot{\sigma}(t_0)=-a(x_0).
         \end{equation}
         
 We conclude the following statement. 
    \begin{proposition}\label{Hamvec}
        Let $\theta(t)$ be a round-trip orbit of a convex Hamiltonian $H$, and $R$ be the reversing involution subjected to $H$. If $\theta(t_0)=x_0$ is a non-brake point, then 
            \begin{equation}\label{confor.symp.}
                dR_{x_0}V_H(x_0)=-a(x_0)V_H\big(R(x_0)\big),
            \end{equation}
         where $V_H$ denotes the Hamiltonian vector field of $H$, and $a(x)$ is introduced above in (\ref{lin.dep.same-energy}).     
    \end{proposition}
        Let $\omega$ be symplectic form on $T^*M$. A diffeomorphism $f:T^*M \to T^*M$ is \textit{conformally symplectic} if there exists $\alpha :T^*M \to \mathbb{R}\setminus\{0,1\}$ such that $f^*\omega=\alpha\omega$. In our setting $\omega$ is the canonical symplectic form. \\ 
        We say $\alpha$ is the conformality ratio of $f$. \\ 
    The conformality ratio of a conformally symplectic map is locally constant, see \cite{Libermann}.
    
    A conformally symplectic diffeomorphism $f$ is called \textit{anti-symplectic} if $\alpha \equiv -1$. 

    Recall that, we say a Hamiltonian is reversible if its associated reversing involution is anti-symplectic; see Definition \ref{rev.Ham}. 
    
    Note that a non-reversible Hamiltonian might admit a reversible orbit. That is because, $dR_{\theta(t)}$ is anti-symplectic along an orbit segment (see Definition \ref{rev.orbit}) does not, by itself, imply that $R$ is anti-symplectic.

    Assume that $\theta$ is a reversible orbit of $H$. By Definition \ref{rev.orbit}, $dR_{\theta(t)}$ is anti-symplectic at a non-brake time $t$. That is to say, 

        $$
            (dR_{\theta(t)})^TJdR_{\theta(t)}=-J, \qquad J=\begin{bmatrix}
                0 & I \\ -I & 0 
            \end{bmatrix}.
        $$
   By (\ref{dR}), for a non-brake time $t$,
        \begin{itemize}
            \item $\partial_q\tilde{p}\big(\theta(t)\big)$ is symmetric
            \item $\partial_p\tilde{p}\big(\theta(t)\big)=-I$. 
        \end{itemize}
    Moreover, Proposition \ref{Hamvec}, Definition \ref{rev.orbit}, and (\ref{dR}) imply the following. 
        \begin{proposition}\label{anti-symp}
            If $\theta(t)$ is a reversible orbit of a convex Hamiltonian $H$, then $\dot{\sigma}(t)=-1$ for all non-brake times $t$. Where, $\sigma$ is introduced in Definition \ref{Def.RTO}.  
        \end{proposition}
        \begin{proof}
            Let $R$ be the reversing involution subjected to $H$. By Definition \ref{rev.Ham}, $dR_{\theta(t)}$ is anti-symplectic for all non-brake times $t$. So, by Proposition \ref{Hamvec} $a\big(\theta(t)\big)=1$ for all non-brake times $t$, and then (\ref{a.sigma.rel.}) concludes the proof. 
        \end{proof}

    \section{Proof of the main theorem}
    \subsection{Foundations of the proof}
    Consider a $C^2$ classical Hamiltonian \\$H:T^*M \to \mathbb{R}$ as $H(q,p)=\langle A(q)p ,p \rangle$. 
    Let $F \in \mathcal{X}(M)$.
    
    We re-write (\ref{lin.dep.same-energy}) for $K(q,p)=H(q,p)+\langle F(q),p \rangle$,

    \begin{equation}\label{purt.eq}
        \begin{cases}
            \partial_pH(q,p)+F(q)=-a(q,p)\big(\partial_pH(q,\tilde{p})+F(q)\big) \\ 
            H(q,p)+\langle F(q),p \rangle=H(q,\tilde{p})+\langle F(q),\tilde{p} \rangle
        \end{cases}.
    \end{equation}
    That is to say, given $(q,p) \in T^*M$, there exist unique $a(q,p)\in \mathbb{R}^+$ and unique $
    \tilde{p}(q,p)\in T_qM$ such that (\ref{purt.eq}) holds. 

    Note that $a$ and $\tilde{p}$ depend on $K$; although, for briefness of notation this is not reflected in the above equation.  

    Let $\theta(t)=\big(Q(t),P(t)\big)$ be  a reversible orbit of $(q,p) \mapsto H+\langle F(q),p \rangle +u(q)$. Equation (\ref{purt.eq}) above implies the following for all non-brake times $t$
        \begin{small}
        \begin{equation}\label{der.eq.}
              \begin{aligned}
                \partial^2_{qp}H(\theta(t))&+DF(Q(t))=-\partial_qa(\theta(t))\big(\partial_pH(R_K(\theta(t)))+F(Q(t))\big)\\ &-a(\theta(t))\big(\partial^2_{qp}H(R_K(\theta(t)))+\partial^2_{pp}H(R_K(\theta(t)))\partial_q\tilde{p}(\theta(t))+DF(Q(t))\big),
            \end{aligned}
        \end{equation}
        \end{small}where $DF$ is the Jacobian of $F$. 
    
    \vspace{2mm}
    \noindent 
    \textbf{Hypothesis 1}. $\partial_qa\big(\theta(t)\big)=0$, for $t$ near a non-brake time $t_0$. 
    \vspace{2mm}
    
    In the following two propositions, we show that Hypothesis 1 holds after applying a specific vertical symplectic change of coordinates. 
 \begin{proposition}\label{normalform}
            Let $K:T^*M \to \mathbb{R}$ be a given $C^2$ Hamiltonian. Assume that $\theta(t)=\big(Q(t),P(t)\big) \in K^{-1}(e)$ is a reversible orbit of $K$, and $t_0$ is a non-brake time i.e. $\partial_pK\big(\theta(t_0)\big) \ne 0$. There exists an open neighbourhood $\mU \subset M$ of $Q(t_0)$ and a vertical symplectomorphism $\Psi:T^*\mU \to T^*\mU$ such that, if $\bar{K}:= K\circ \Psi^{-1}$, then 
            we have
                \begin{itemize}
                    \item $\Psi\big(R_K(\theta(t))\big)=\big(Q(\sigma(t)),0\big),$ for $t$ near $t_0$
                    \item $\bar{K}(q,0)= e$, and $\partial_q \bar{K}(q,0)=0$, for all $q \in \mU$. 
                \end{itemize}
         Where, $R_K$ is the reversing involution subjected to $K$, and $\sigma$ is introduced in Definition \ref{Def.RTO}.
        \end{proposition}
        \begin{proof}
            Let $Q=\big(Q_1,Q_2, \hdots, Q_d\big)$. By assumption $\partial_pK\big(\theta(t_0)\big) \ne 0$, so we are able to impose, on the Hamilton-Jacobi equation $K\big(q,dg(q)\big)=e$, a \textit{non-characteristic} (see Lemma 1 in Section 3.2.3 of \cite{Evans10}) boundary condition: 
                \begin{equation}\label{HJ-eq}
                    \begin{cases}
                        K\big(q,dg(q)\big)=e \\
                            g\big(Q_1(t_0),\hat{q}\big)=0 
                    \end{cases}, \quad q \in \big\{Q_1\big(\sigma(t)\big) \mid t \in (-\delta, \delta)\big\} \times \mY.
                \end{equation}
          
          By Theorem 2, Section 3.2.4 of \cite{Evans10}, there exists $\delta>0$ and an open neighbourhood $\mY \subset \mathbb{R}^{d-1}$ such that the boundary value problem above admits a $C^2$ solution defined on an open neighbourhood $\mU$ of $Q(t_0)$ 

          Given such a solution $g$, consider the vertical symplectomorphism \\ $\Psi:T^*\mU \to T^* \mU$, defined as  
          $$(q,p) \mapsto (q,p-dg(q)).$$ 

          We have $\Psi\big(\theta(\sigma(t))\big)=\big(Q(\sigma(t)),0\big)$, for $t$ near $t_0$. Moreover, if $\bar{K}:=K \circ \Psi^{-1}$, then $\bar{K}(q,0)=e$ for all $q \in \big\{Q_1\big(\sigma(t)\big) \mid t \in (-\delta, \delta)\big\} \times \mY$.  
        \end{proof}
            \begin{remark}
                       The vertical symplectomorphism $\Psi$ introduced above maps $R_K\big(\theta(t)\big)$ to $\big(Q(t),0\big)$ for all $t$ near a non-brake time $t_0$. However, since $\Psi$ changes the vertical fibers along $Q(t)$, and for each $t$ the points  $\theta(t)$ and $R_K\big(\theta(t)\big)$ are in the same vertical fiber, $\Psi$ alters $\theta(t)$ as well for $t$ near $t_0$. We keep track of this fact throughout the following proofs.          
            \end{remark}
    \begin{proposition}\label{Hyp1.holds-1}
        Assume that $\theta(t)$ is a reversible orbit of $K(q,p)=H(q,p)+\langle F,p\rangle$. Hypothesis 1 holds automatically for $t$ near a non-brake time $t_0$, in the coordinates given by Proposition \ref{normalform}. 
    \end{proposition}

    \begin{proof}
        Since $\theta$ is reversible, $a\big(\theta(t)\big) =1$ for all $t$ near $t_0$, so we have 
            $$
                da(\theta(t)).V_K(\theta(t))=0.
            $$
        Where, $V_K$ denotes the Hamiltonian vector field of $K$. Therefore, 
            \begin{equation} \label{aq=0}
                \partial_qa(\theta(t))\partial_pK\big(R_K(\theta(t)\big)=\partial_p a(\theta(t))\partial_q K\big(R_K(\theta(t))\big).
            \end{equation}
        As $t_0$ is a non-brake time, $\partial_pK\big(R_K(\theta(t))\big) \ne0$. Therefore, we are able to perform the change of coordinates $\Psi$ introduced in Proposition \ref{normalform}. If $\bar{K}:=K \circ \Psi^{-1}$, then $\partial_q \bar{K}\big(\Psi(R_K(\theta(t)))\big)=\partial_q\bar{K}\big(Q(t),0\big)=0$ for $t$ near $t_0$. \\
        If $\bar{\theta}(t):=\Psi\big(\theta(t)\big)$, then 
            \begin{equation}\label{vanish}
                \partial_qa(\bar{\theta}(t))\big(\partial_p\bar{K}(Q(t),0)\big)=0, \quad \text{for $t$ near $t_0$}.
            \end{equation}
        Since $\partial_p\bar{K}(Q(t),0) \ne 0$, (\ref{aq=0}) implies that $\partial_qa(\bar{\theta}(t))=0$. 
    \end{proof}

    The above proposition implies the following. 
    \begin{proposition}\label{Prop-sym}
        Let $H(q,p)=\langle A(q)p,p \rangle$ be a classical Hamiltonian, and \\ $F \in \mathcal{X}(M)$. Assume that $K(q,p)=H(q,p)+\langle F(q),p\rangle$ admits a reversible orbit \\$\theta(t)=\big(Q(t),P(t)\big)$. Let $t_0$ be a non-brake time. For each $t$ near $t_0$ we have 
        \begin{small}
        \begin{equation}\label{Dfin}
            DF(Q(t)) \in A\big(Q(t)\big)\mathcal{S}(d)-\frac{1}{1+a_{\bar{K}}(\bar{\theta}(t))}\partial^2_{qp}\bar{H}\big(\bar{\theta}(t)\big)-\frac{a_{\bar{K}}(\bar{\theta}(t))}{1+a_{\bar{K}}(\bar{\theta}(t))}\partial^2_{qp}\bar{H}\big(Q(t),0\big),
        \end{equation}
        \end{small}where, we denoted by $\mathcal{S}(d)$ the set of symmetric $d \times d$ matrices, $\Psi$ is the coordinates provided by Proposition \ref{normalform}; moreover, $\bar{K}=K \circ \Psi^{-1}$, $\bar{H}=H \circ \Psi^{-1}$, and \\ $\Psi\big(\theta(t)\big)=:\bar{\theta}(t)$.
    \end{proposition}
\begin{proof}
    As $\theta(t)$ is assumed to be reversible, $\partial_q\tilde{p}\big(\theta(t)\big)$ must be symmetric for all $t$ (see Section 2).

    Let $t_0$ be a non-brake point.
    The claim follows by (\ref{der.eq.}), and Proposition \ref{Hyp1.holds-1}.

\end{proof}

The following lemma leads to a refinement of (\ref{Dfin}) in the claim of Proposition \ref{Prop-sym}. 

\begin{lemma}\label{a_barK}
    In the setting of Proposition \ref{Prop-sym}, $a_{\bar{K}}\big(\bar{\theta}(t)\big)=a_{K}(\theta(t)) = 1$ for all $t$ near $t_0$, where $\bar{\theta}(t)=\Psi\big(\theta(t)\big)$.
\end{lemma}
    \begin{proof}
        As $\Psi$ is the vertical symplectomorphism, $\dot{Q}(t)$ will be preserved after the change of coordinates. Therefore, the scaling factor of $\partial_pK({\theta}(t))$ and $\partial_pK\big(R_K(\theta(t))\big)$ is the same as the scaling factor of $\partial_p\bar{K}(\bar{\theta}(t))$ and $\partial_p\bar{K}\big(Q(t),0\big)$ for all $t$ near a non-brake time $t_0$. So, $a_{\bar{K}}\big(\bar{\theta}(t)\big)=a_{K}(\theta(t))$.

        Since $\theta(t)$ is reversible, $a_K(\theta(t)) = 1$ for all non-brake times $t$.
    \end{proof}

    Recall that, as $H$ is convex, $A(x)$ is invertible for all $x \in T^*M$. For a given $F \in \mathcal{X}(M)$ and a given continuous mapping $B:T^*M \to \mathbb{M}(d)$, define \\ $G_F:T^*M \to \mathbb{M}(d)$ as  
        \begin{equation}\label{G_F}
            G_F(x):=A^{-1}(q)\big(DF(q)-B(x)\big).
        \end{equation}
    In above, $\mathbb{M}(d)$ refers to the set of all $d \times d$ matrices. 
        
        The following proposition is an immediate implication of Proposition \ref{Prop-sym} and Lemma \ref{a_barK}.
   \begin{proposition}\label{F.in}
        Suppose that $x_0=(q_0,p_0)$ is a non-brake point on a reversible orbit of $K(q,p)=H(q,p)+\langle F(q),p \rangle$,
        if $B:T^*M \to \mathbb{M}(d)$ is given such that 
         $$
             \bar{B}(\bar{x}_0):=-\frac{1}{2}\partial^2_{qp}\bar{H}(\bar{x}_0)-\frac{1}{2}\partial^2_{qp}\bar{H}(q_0,0), \qquad \bar{H}:=H \circ \Psi^{-1}, \quad \bar{x}_0:=\Psi(x_0).
         $$
        Then, we have $$G_F(\bar{x}_0)\in \mathbb{S}(d),$$ where, $G_F$ is defined in (\ref{G_F}), and $\Psi$ is given in Proposition \ref{normalform}.
   \end{proposition}

   Given $F \in \mathcal{X}(M)$, define $Z_F: T^*M \to \mathbb{S}^-(d)$ as 
    \begin{equation}\label{Z_F}
        Z_F(x)= G_F(x)-\big(G_F(x)\big)^T,
    \end{equation}
    where $\mathbb{S}^-(d)$ denotes the set of skew-symmetric $d \times d$ matrices.

        Note that both $Z_F$ and $G_F$ depend on a given continuous mapping \\ $B:T^*M \to \mathbb{M}(d)$. We sometimes insist on this dependence by writing $Z_{F,B}$.

    Consider a vertical symplectomorphism $\Psi$ given as $(q,p) \mapsto \big(q,p+dg(q)\big)$. Let us denote the new coordinates by $\bar{x}=\Psi(x)$. 
    Moreover, let 
        \begin{equation}\label{B-newcoor.}
            \bar{B}(\bar{x}):=-\frac{1}{2}\partial^2_{qp}\bar{H}(\bar{x})-\frac{1}{2}\partial^2_{qp}\bar{H}(q,0),
        \end{equation} 
     where $H=\langle A(q)p,p \rangle +u(q)$ is a classical Hamiltonian and 
    $$\bar{H}:=H \circ \Psi^{-1}.$$ 
    
    Let $Z_{F,\bar{B}}$ be defined in terms of $\bar{B}(\bar{x})$ given in (\ref{B-newcoor.}). We aim to write $Z_{F,\bar{B}}$ in terms of 
        $$
            B(\bar{x}):=-\frac{1}{2}\partial^2_{qp}H(\bar{x})-\frac{1}{2}\partial^2_{qp}H(q,0). 
        $$
    We have 
        \begin{equation}
            \begin{aligned}
                  \partial^2_{qp}\bar{H}|_{\bar{x}}&=\partial^2_{qp}H|_{\bar{x}}+A(q)D^2g(q). \\ 
                  \partial^2_{qp}\bar{H}|_{(q,0)}&=\partial^2_{qp}H|_{(q,0)}+A(q)D^2g(q).
            \end{aligned} 
        \end{equation}
    So, noting that the Hessian of $g$ and $A(q)$ are symmetric, we have
        \begin{align*}
           Z_{F,\bar{B}}(\bar{x})&=A^{-1}(q)\bigg(DF(q)+\frac{1}{2}\partial^2_{qp}H|_{\bar{x}}+\frac{1}{2}\partial^2_{qp}H|_{(q,0)}+A(q)D^2g(q) \bigg) \\ & \hspace{2mm}-\bigg(\big(DF(q)\big)^T+\frac{1}{2}(\partial^2_{qp}H|_{\bar{x}})^T+\frac{1}{2}(\partial^2_{qp}H|_{(q,0)})^T+D^2g(q)A(q)\bigg)A^{-1}(q) \\ 
           &= A^{-1}(q)\bigg(DF(q)+\frac{1}{2}\partial^2_{qp}H|_{\bar{x}}+\frac{1}{2}\partial^2_{qp}H|_{(q,0)} \bigg)& \\& \hspace{2mm}+\bigg(DF(q)+\frac{1}{2}\partial^2_{qp}H|_{\bar{x}}+\frac{1}{2}\partial^2_{qp}H|_{(q,0)} \bigg)^TA^{-1}(q) \\ 
           &=Z_{F,B}(\bar{x}). 
        \end{align*}

   We conclude the following statement. 
   \begin{proposition}\label{Prop17}
       Let $\Psi:T^*M \to T^*M$ be a vertical change of coordinates. Denote $\bar{H}=H \circ \Psi^{-1}$, and $\bar{x}=\Psi(x)$. Both 
       $B_H(\bar{x}):=-\frac{1}{2}\partial^2_{qp}H(\bar{x})-\frac{1}{2}H(q,0),$
       and 
       $B_{\bar{H}}(\bar{x}):=-\frac{1}{2}\partial^2_{qp}\bar{H}(\bar{x})-\frac{1}{2}\bar{H}(q,0)$ 
       give rise to the same mapping $Z_F(\bar{x})$ that is defined in (\ref{G_F}) and (\ref{Z_F}). 
   \end{proposition}
  In other words, if $\Psi$ is a vertical symplectomorphism, $B(x)=\partial_{qp}^2H(x)$ gives rise to $Z_F(x)$; and, $B(x)=\partial_{qp}^2(H\circ \Psi)(x)$ gives rise to $Z_F \circ \Psi (x)$. So, a vertical change of coordinates applied to $H$ changes the coordinates of $Z_F:T^*M \to \mathbb{S}^-$ accordingly, and it does not induce any further change on the mapping $Z_F$ itself. 
  \subsection{Parametric transversality} Now we study the behaviour of $Z_F$ when $F$ varies generically. 
    \begin{proposition}\label{Transver.}
        Let $K(q,p)=H(q,p)+\langle F(q),p\rangle$, where $F \in \mathcal{X}(M)$, and \\ $H(q,p)=\langle A(q)p ,p \rangle +u(q)$ is a classical Hamiltonian. Let $k \in \mathbb{Z}^+$ be given such that $k(d-1)>4$. For a given continuous mapping $B:T^*M \to \mathbb{M}(d)$, and given small enough $t_1,t_2, \hdots, t_k \in \mathbb{R}$, we define $\mZ: T^*M \times \mathcal{X}(M) \to \big(\mathbb{S}^-(d)\big)^k$ as 
            $$
                (x,F) \mapsto \bigg(Z_F\big(\phi^{t_1}(x)\big),Z_F\big(\phi^{t_2}(x)\big), \hdots, Z_F\big(\phi^{t_k}(x)\big)\bigg),
            $$
        where $\phi^t(x)$ is the Hamiltonian flow of $K$, and $Z_F$ is defined in (\ref{Z_F}) and (\ref{G_F}).
        The mapping $\mZ$ is transverse to $\{0\} \subset \big(\mathbb{S}^{-}(d)\big)^k$ at a given point $(x_0, F_0) \in T^*M \times \mathcal{X}(M)$.          
    \end{proposition}
        \begin{proof}

            Denote by $\delta F$ the infinitesimal variation of $F$. As a matter of fact, $\delta F$ belongs to the tangent space of $\mathcal{X}(M)$ at $F_0$. Given $F \in \mathcal{X}(M)$, the tangent space $T_{F}\mathcal{X}(M)$ is isomorphic to $ \mathcal{X}(M)$.

            To prove the claim, it is enough to show that, given $(x_0, F_0) \in T^*M \times \mathcal{X}(M)$, the variation of $\mZ$ with respect to $F$ at $(x_0, F_0)$ i.e.
            $$\delta_F \mZ(x_0,F)|_{F_0} : T_{F_0}\mathcal{X}(M) \to T_{\mathcal{Z}(x_1,x_2, \hdots, x_k,F_0)}\big(\mathbb{S}^-\big)^k, \qquad \text{where} \quad x_i=\phi^{t_i}(x_0),$$
            is onto.
            
            Recall that $A(q)$ is symmetric for all $q\in M$. We compute the variation of the i-th component of $\mZ$, namely $\mZ_i$, with respect to $F$. Let $x_i=(q^i,p^i)$, we have 

            \begin{equation}
                \delta_F \mZ_i(x_0,F)|_{F_0}=A^{-1}(q^i)\big(D (\delta F_0)(q^i)\big)
                - \big(D (\delta F_0)(q^i)\big)^TA^{-1}(q^i).
            \end{equation} 

            Let $S \in \mathbb{S}^-$ be given. The equation 
            \begin{equation}\label{eq-delta}
                D(\delta F_0)(q^i)=\frac{1}{2}A(q^i)S, \quad \delta F_0 \in T_{F_0}\mathcal{X}(M),
            \end{equation}
            admits a solution. That is to say, there exists $\delta F_0 \in T_{F_0}\mathcal{X}(M)$ such that the above equation holds for all $i \in\{1,2, \hdots,k\}$.
        \end{proof}
    
    \begin{proposition}\label{par.Transver}
        Let $\Pi:T^*M \times \mathcal{X}(M) \to \mathcal{X}(M)$ be the projection mapping i.e. $(x,F) \mapsto F$. In the setting of Proposition \ref{Transver.}, for any given continuous \\ $B :T^*M \to \mathbb{M}(d)$, the projection $\Pi\big(\mZ^{-1}(0)\big)$ is a closed nowhere dense subset of $\mathcal{X}(M)$. 
    \end{proposition}
    \begin{proof}
    As $\mZ$ is continuous, $\mZ^{-1}(0)$ is closed. The image of any closed set under the projection map is closed, so $\Pi\big(\mZ^{-1}(0)\big) \subset \mathcal{X}(M)$ is closed.
    
        We prove the other claim by a parametric transversality argument. 
        
        By Proposition \ref{Transver.}, $\mZ$ is transverse to $\{0\}$. So, $\mZ^{-1}(0)$ is a submanifold, and the co-dimension of $\mZ^{-1}(0) \subset T^*M \times \mathcal{X}(M)$ is at most $\frac{kd(d-1)}{2}$. Since $k(d-1)>4$, we have $\frac{kd(d-1)}{2}>2d=\dim (T^*M)$. \\ 
        The projection mapping $\Pi$ is Fredholm. Note that as $M$ is compact $\mathcal{X}(M)$ is a Banach space. So by Sard-Smale theorem, $\Pi\big(\mZ^{-1}(0)\big) \subset \mathcal{X}(M)$ is nowhere dense. 
    \end{proof}
        \begin{remark}
            If $d>5$, it is enough to define $\mZ$ as $(x,F) \to Z_F(x)$. The method used above--to consider $k$ nodes $Z(\phi^{t_i}(x))$--is applied to cover the lower dimensional cases $2 \leq d \leq 5$.
        \end{remark}
  
\subsection{Proof of the main theorem} We provide a proof for Theorem $\ref{mainthm}$.
    \begin{proof}[Proof of Theorem \ref{mainthm}] 
    Let $H:T^*M \to \mathbb{R}$ be a classical Hamiltonian, and let \\ $F \in \mathcal{X}(M)$ be given. \\ 
    Assume that $K(q,p)=H(q,p)+\langle F(q),p\rangle$ admits a reversible orbit.

   Let a continuous mapping $B:T^*M\to \mathbb{M}(d)$ be given as 
  
         $$
             B(x):=-\frac{1}{2}\partial^2_{qp}H\big(x\big)-\frac{1}{2}\partial^2_{qp}H(q,0).
         $$    
 Also, let $Z_F$ and $\mZ$ be defined in terms of $B$ given above; see (\ref{G_F}), (\ref{Z_F}), and Proposition \ref{Transver.}.
 
    By Propositions \ref{F.in} and \ref{Prop17}, there exists $\bar{x}_0 \in T^*M$ such that $G_{F}(\bar{x}_0) \in \mathbb{S} (d)$, so $Z_{F}(\bar{x}_0)=0$. Given small enough $t_1,t_2, \hdots t_k \in \mathbb{R}$, where $k(d-1)>4$, we define $\mZ$ as stated in Proposition \ref{Transver.}. We have, 
        \begin{equation}
            F \in \Pi\big(\mZ^{-1}(0)\big).
        \end{equation}
     
By Proposition \ref{Transver.}, the mapping $\mZ$ is transverse to $\{0\} \subset \mathbb{S}^-$ at all \\ $(x,F) \in M \times \mathcal{X}(M)$.
 
 So, by Proposition \ref{par.Transver}, $
     \Pi\big(\mZ^{-1}(0)\big)\subset \mathcal{X}(M)$ 
     is nowhere dense and closed.

\end{proof}
   \noindent \textbf{Acknowledgement}. The idea to remove reversible orbits by a magnetic perturbation emerged in a discussion with Stefan Suhr in January 2022. Warm thanks to Guowei Yu for related discussions. \\ 
   The results of this paper are not driven by Large Language Models. 
       
     \nocite{arnaud2026conformallysymplecticdynamics}
\printbibliography

\end{document}